\documentclass[11pt,a4paper]{article}
\usepackage[T1]{fontenc}
\usepackage[utf8]{inputenc}
\usepackage[english]{babel}
\usepackage[a4paper,textwidth=157mm,top=27mm,bottom=26mm,headheight=15pt,headsep=16pt]{geometry}
\usepackage{amsmath,amsthm,mathtools}
\usepackage{newtxtext,newtxmath}
\usepackage{microtype,graphicx}
\usepackage{fancyhdr,titlesec,xcolor}
\definecolor{ink}{HTML}{192735}
\definecolor{link}{HTML}{075B69}
\usepackage[unicode,colorlinks,linkcolor=link,citecolor=link,urlcolor=link,
  pdftitle={Small nonzero central values in two families of Dirichlet L-functions},
  pdfsubject={Quadratic characters of conductor 8p under GRH and unconditional estimates for primitive characters of prime conductor},
  pdfkeywords={Dirichlet L-functions, central values, resonance, quadratic characters, prime conductors}]{hyperref}
\usepackage{bookmark}
\newcommand{\AuthorName}{Zikang Dong, Weijia Wang, Hao Zhang, and Shengbo Zhao}
\author{\AuthorName}
\hypersetup{pdfauthor={\AuthorName}}
\newcommand{\address}[1]{\par\addvspace{8pt}\noindent\authoraddress#1\endaddress\par\nobreak}
\def\authoraddress(#1) #2\endaddress{\textsc{(#1)} #2}
\newcommand{\email}[1]{\noindent\emph{E-mail address}\enspace
  \href{mailto:#1}{\nolinkurl{#1}}\par}
\newcommand{\paperheading}{Small nonzero central values of Dirichlet $L$-functions}
\fancypagestyle{first}{\fancyhf{}\fancyfoot[C]{\small\thepage}}
\titleformat{\section}{\large\bfseries\color{ink}}{\thesection.}{.55em}{}
\titlespacing*{\section}{0pt}{12pt plus 3pt minus 2pt}{6pt}
\numberwithin{equation}{section}
\newtheoremstyle{mainresult}{2pt}{5pt}{\itshape}{}{\bfseries}{.}{.5em}{}
\theoremstyle{mainresult}
\newtheorem{theorem}{Theorem}[section]
\newcommand{\resultheading}[1]{\par\addvspace{5pt}\noindent
  {\color{ink}\scshape #1}\par\nobreak}
\theoremstyle{plain}
\newtheorem{lemma}[theorem]{Lemma}
\newtheorem{proposition}[theorem]{Proposition}
\newtheorem{corollary}[theorem]{Corollary}
\theoremstyle{remark}
\newcommand{\E}{\mathcal E_{q,d}}
\newcommand{\EX}{\mathbb E_X}
\newcommand{\Prob}{\mathbb P_X}
\newcommand{\chiP}{\chi_{8p}}
\newcommand{\Zodd}{\zeta_{\mathrm{odd}}}
\newcommand{\Hcal}{\mathcal H}
\titleformat{\subsection}{\normalsize\bfseries\color{ink}}{\thesubsection.}{.5em}{}
\titlespacing*{\subsection}{0pt}{10pt plus 2pt minus 2pt}{4pt}
\usepackage{booktabs}
\newcommand{\cP}{\mathcal P}
\newcommand{\cB}{\mathcal B}
\newcommand{\cM}{\mathcal M}
\newcommand{\cU}{\mathcal U}
\newcommand{\cS}{\mathcal S}
\newcommand{\Lc}{L_\chi}
\newcommand{\half}{\tfrac12}
\newcommand{\eps}{\varepsilon}
\newcommand{\1}{\mathbf 1}
\newcommand{\Ht}{\operatorname{ht}}
\newcommand{\arx}[1]{\href{https://arxiv.org/abs/#1}{\textup{arXiv:#1}}}
\newcommand{\journal}[2]{\href{https://doi.org/#1}{#2}}
\newcommand{\num}{\operatorname{num}}
\newcommand{\den}{\operatorname{den}}
\begin{document}
\thispagestyle{first}
\pdfbookmark[0]{Small nonzero central values in two families}{article}
\begingroup
\linespread{1}\selectfont
\setlength{\parskip}{1pt}
\begin{center}
{\fontsize{19}{23}\selectfont\bfseries\color{ink}
Small nonzero central values 
of Dirichlet \(\boldsymbol{L}\)-functions\par}
\vspace{5pt}
{\large\scshape\AuthorName\par}
\end{center}
\begin{list}{}{\setlength{\leftmargin}{1.4em}\setlength{\rightmargin}{1.4em}}
\item[]\small\textsc{Abstract.}
Fix $0<c<1$ and put $\Phi(x)=\sqrt{\log x\,\log_3 x/\log_2 x}$.
Assuming the generalized Riemann hypothesis, we give a lower bound
for the number of primes $p$ with $X<8p\le2X$ and
$0<L(\half,\chi_{8p})<e^{-c\Phi(X)}$. For almost all primes $q$
we prove an unconditional analogue, counting primitive characters
of each parity with $0<|L(\half,\chi)|<e^{-c\Phi(q)}$.
Both counts are at least $x\exp(-C\log x/((\log_2 x)^\theta\log_3 x))$
for suitable $\theta>0$, with $x=X$ or $q$, respectively. For every
sufficiently large prime we obtain $q^{1-o(1)}$ such characters of
each parity if we replace the upper bound by
$\exp(-c\sqrt{\log q/\log_2 q})$. In the two estimates involving
$\Phi$, omitting the initial blocks of primes from the resonator
reduces its fourth moment.
\end{list}

\setlength{\abovedisplayskip}{5pt}
\setlength{\belowdisplayskip}{5pt}
\setlength{\abovedisplayshortskip}{2pt}
\setlength{\belowdisplayshortskip}{3pt}
\section{Introduction}\label{sec:intro}
We consider two ways of counting small nonzero central values. In
the quadratic family we vary the conductor. For a given prime modulus
we count even and odd primitive characters separately. Write $\log_j$
for the $j$-fold iterated natural logarithm and put
\begin{equation}\label{eq:scales}
 \Phi(x)=\sqrt{\frac{\log x\,\log_3 x}{\log_2 x}},\quad
 \Psi(x)=\sqrt{\frac{\log x}{\log_2 x}},\quad
 \Lambda_\theta(x)=\frac{\log x}{(\log_2 x)^\theta\log_3 x}.
\end{equation}
For a fundamental discriminant $D$, let $\chi_D(n)=(\frac{D}{n})$
denote the Kronecker symbol. For odd primes $p$ we take $D=8p$ and write
\[
 \cP_X=\{p\ \text{prime}: X<8p\le 2X\},\qquad L_p=L(\half,\chiP).
\]
\resultheading{Quadratic characters under GRH}
\begin{theorem}\label{thm:main}
Assume GRH for all Dirichlet $L$-functions, including $\zeta(s)$.
Fix $0<c<1$ and $0<\theta<1-c^2$. For some $C=C(c,\theta)>0$
and all sufficiently large $X$,
\begin{equation}\label{eq:main}
 \#\{p\in\cP_X:0<L_p<e^{-c\Phi(X)}\}
 \ge X\exp\big(-C\Lambda_\theta(X)\big).
\end{equation}
\end{theorem}
The two results for characters of prime conductor are unconditional.
Given an odd prime $q$, let $\mathcal X_d(q)$ denote the set of primitive
characters modulo $q$ satisfying $\chi(-1)=(-1)^d$, where $d\in\{0,1\}$. Put
\[
 L_\chi=L(\half,\chi),\qquad
 N_d(q,t)=\#\{\chi\in\mathcal X_d(q):0<|L_\chi|<t\}.
\]
\resultheading{Almost all prime conductors}
\begin{theorem}\label{thm:almost}
Fix $0<c<1$, $\eps>0$ and
$0<\theta<\min\{1-c^2,2\eps/(c^2+2\eps)\}$.
There are constants $C>0$ and $Q_0$, depending only on $c,\eps,\theta$,
such that for $Q\ge Q_0$ both parities satisfy
\[
 N_d(q,e^{-c\Phi(q)})\ge q\exp\big(-C\Lambda_\theta(q)\big)
\]
for all but at most $Q^{(1+c^2)/2+\eps}$ primes $q\in(Q,2Q]$.
\end{theorem}
\resultheading{Every large prime conductor}
\begin{theorem}\label{thm:all}
For each $0<c<1$, all sufficiently large primes $q$ and both parities,
\[
 N_d(q,e^{-c\Psi(q)})\ge q\exp\left(-C_c\frac{\log q}{\log_2 q}\right)
\]
for some $C_c>0$.
\end{theorem}
\vfill
\noindent\begin{minipage}{\textwidth}
\hrule width .26\textwidth height .35pt\vspace{4pt}
\small
\emph{Keywords.} Dirichlet $L$-functions, small central values, resonance, nonvanishing.
\end{minipage}
\par\endgroup

\newpage
\subsection{Consequences of the main theorems}
For any fixed $0<c<1$ we may choose $\theta$ positive in both theorems
involving $\Phi$. When $\eps<(1-c^2)/2$, Theorem~\ref{thm:almost} gives a
power saving for the number of exceptional primes, with the same
exceptional set for both parities. There is just one real nonprincipal
character modulo an odd prime. Thus both results for prime conductors
hold for nonreal characters alone, on increasing $C$ and the corresponding
constant in the last theorem.

\begin{corollary}\label{cor:fields}
Assume GRH as in Theorem~\ref{thm:main}. Fix $0<c<1$ and $0<\theta<1-c^2$.
For some $C=C(c,\theta)>0$ and all sufficiently large $X$, at least
$X\exp(-C\Lambda_\theta(X))$ distinct real quadratic fields $K$ of
discriminant $8p\in(X,2X]$, with $p$ prime, satisfy
\[
  -e^{-c\Phi(X)}<\zeta_K(\half)<0.
\]
\end{corollary}
\begin{proof}
For $K=\mathbb Q(\sqrt{2p})$ one has
$\zeta_K(s)=\zeta(s)L(s,\chiP)$ and $\operatorname{disc}(K)=8p$.
The alternating series for $(1-2^{1-s})\zeta(s)$ gives $\zeta(\half)<0$.
Choose $c<c'<\sqrt{1-\theta}$ and apply Theorem~\ref{thm:main} with $c'$
and the same $\theta$. For large $X$,
$|\zeta(\half)|e^{-c'\Phi(X)}<e^{-c\Phi(X)}$, and distinct primes give
distinct fields.
\end{proof}

\subsection{Previous work}
Soundararajan \cite[Theorem~2]{Sound} used the resonance method to study
extreme central values in the quadratic family.
Caro, Pazuki and Pengo \cite[Theorem~1.2 and Remark~1.3]{CPP} pointed out
a sign issue in the argument for small values. By comparing the first
two moments weighted by the square of a resonator, they proved
unconditionally that every sufficiently large dyadic interval $[X,2X]$
contains a positive fundamental discriminant $D$ with
\[
 0<|L(\half,\chi_D)|\le \exp\big(-(1/\sqrt5+o(1))\Psi(X)\big).
\]
In Theorem~\ref{thm:main} we assume GRH and restrict the discriminants
to those of the form $8p$. We can then count strictly positive central
values below the smaller threshold $e^{-c\Phi(X)}$.

Under GRH, Darbar and Maiti \cite{DM} proved a lower bound of
$\exp((1/2+o(1))\Phi(X))$ for the maximum of quadratic central values,
and Gao \cite{Gao} obtained the same leading constant in the exponent
for discriminants $8p$.
In \cite{DWZZ1,DWZZ2} we increased the constant in the exponent to $1$
in both cases. Dong and Liu \cite{DLIU} counted large values for quadratic
Hecke characters assuming GRH for finite-order Hecke $L$-functions.
For prime quadratic twists of elliptic curves, Dong and Li \cite{DL}
used a logarithmic upper bound under GRH that allows the central
value to vanish.

For prime $q$, Proposition~1.1 and Theorem~1.2 of Bui, Evans, Lester
and Pratt \cite{BELP} imply that for every fixed $a>0$,
\[
 \#\{\chi\bmod q\text{ primitive}:0<|L_\chi|<e^{-a\sqrt{\log_2 q}}\}
 \gg_a q .
\]
Indeed, consider the characters for which $\log|L_\chi|/\sqrt{(\log_2 q)/2}$
lies in a fixed bounded interval below $-\sqrt2\,a$. The sum of the
weights $W$ over these characters has modulus $\gg_a q$. Since
$\sum_\chi|W(\chi)|^2\ll q$, the claim follows by Cauchy--Schwarz.
We treat the two parities separately and obtain smaller upper bounds
for the central values. Our lower bounds for the number of characters
fall short of a positive proportion.

For large real parts in the family of odd characters, Dong and Zhao
\cite[Theorem~1.2(2) and Section~4]{DZ} obtained the same exponent
for the number of exceptional primes as in Theorem~\ref{thm:almost}.
We use their method of counting prime divisors to estimate the errors
in two twisted moments and in the fourth moment of the resonator.

\newpage
\section{A resonator for the two families}\label{sec:blocks}
Central zeros contribute nothing to the weighted sums we use to
detect small values. In Section~\ref{sec:quad}, GRH gives the
nonnegativity of $L_p$. For $\eta>0$ the function $t\log(\eta/t)$
extends continuously to $t=0$ with value zero and is positive precisely
on $(0,\eta)$. We therefore multiply the logarithmic upper bound
by $L_p$ before averaging.

For characters of prime conductor in Section~\ref{sec:twists}, we follow
\cite[proof of Theorem~1.2]{CPP} and compare the weighted mean of
$|L_\chi|^2$ with the absolute value of the weighted mean of $L_\chi$.
With the same nonnegative weights in both sums, the triangle inequality
bounds their quotient from below by the smallest nonzero modulus,
provided the denominator is nonzero. We need no information about the
arguments of the $L_\chi$. In both families we use the fourth moment
of the resonator to count the small values.

\subsection{Integer and rational indices}
Let $Z$ be large and write $u=\log Z$, $v=\log_2 Z$ and $w=\log_3 Z$.
We take $Z=X$ in the quadratic family and $Z=Q$ for prime conductors.
For a positive rational number $x$ write $x=\num(x)/\den(x)$ in lowest
terms and put $\Ht(x)=\num(x)\den(x)$. For a positive integer $n$, let
$\kappa(n)$ denote the unique squarefree integer $r$ such that $n/r$
is a square. If $m,n$ are squarefree, then
\begin{equation}\label{eq:bridge}
 \kappa(mn)=\frac{mn}{(m,n)^2}=\Ht(m/n).
\end{equation}
In the quadratic family the main terms come from squares. For a prime
modulus they come from equalities in the congruences given by character
orthogonality. By \eqref{eq:bridge} the same kernel occurs in both
calculations.

Let $\cP$ be a finite set of primes with weights $a_\ell>0$. Denote the
exponent of $\ell$ in $x$ by $\nu_\ell(x)$. Set
$\mathcal V_1=\{0,1\}$ and $\mathcal V_2=\{-1,0,1\}$. For $b=1,2$ put
\[
 \cU_b=\left\{\prod_{\ell\in\cP}\ell^{e_\ell}:
                         e_\ell\in\mathcal V_b\right\},\quad
 r_x=\prod_{\nu_\ell(x)\ne0}(-a_\ell),\quad
 S=\sum_{\ell\in\cP}\frac{a_\ell}{\sqrt\ell},\quad T=\sum_{\ell\in\cP}a_\ell^2 .
\]
The elements of $\cU_1$ are squarefree integers. In $\cU_2$ we allow
primes in the denominator as well. Such ratios also arise in the
construction of de la Bret\`eche and Tenenbaum \cite[Section~2.2]{BT}.
Removing the common factor from their block indices leaves a ratio
of two coprime squarefree integers. Here we use signed multiplicative
coefficients and limit the total number of primes in each block.

\subsection{The choice of primes}
Fix $0<\theta<1$ and $\alpha,\beta>0$ independently of $Z$, and set
\[
 \sigma=1-\theta,\qquad k_0=\lceil v^\theta\rceil,\qquad
 J=\lfloor v/w\rfloor.
\]
Since $k_0=o(J)$, the range $k_0\le k\le J$ is nonempty for large $Z$.
For each such $k$ we adapt the construction of Bondarenko and Seip
\cite[proof of Lemma~2]{BS} and put
\begin{equation}\label{eq:blocks}
 \cB_k=\{\ell\text{ prime}:e^kuv<\ell\le e^{k+1}uv\},\quad
 K_k=\left\lfloor\frac{\beta u}{wk^2}\right\rfloor,\quad
 a_\ell=\frac{\alpha}{k\sqrt\ell}\sqrt{\frac{uv}{w}}\quad(\ell\in\cB_k).
\end{equation}
Let $\cP=\bigcup_{k=k_0}^{J}\cB_k$. Counting primes in the numerator
and denominator together, we put
\[
 \omega_k(x)=\#\{\ell\in\cB_k:\nu_\ell(x)\ne0\},\qquad
 \cM_b=\{x\in\cU_b:\omega_k(x)\le K_k\text{ for } k_0\le k\le J\}.
\]

\newpage
\subsection{The size of the support and the fourth moment}
The exponent in the upper bound for small values depends on $S$,
which receives a contribution proportional to $1/k$ from the $k$th
block. The fourth moment is bounded by $\exp(O(T))$, and the
corresponding contribution to $T$ is proportional to $1/k^2$.
Omitting the first $k_0-1$ blocks thus reduces $T$ by a factor of
order $v^\theta$ while retaining a fixed proportion of $S$.

\begin{lemma}\label{lem:size}
For $b=1,2$ and fixed $\alpha,\beta,\theta$ as above, as $Z\to\infty$,
\begin{gather}
 S=(\sigma\alpha+o(1))\Phi(Z),\quad
 T\sim\alpha^2\Lambda_\theta(Z),\quad
 \max a_\ell\ll w^{-1/2},\quad\min a_\ell\sqrt\ell\to\infty,
 \label{eq:primeweights}\\
 \max_{x\in\cM_b}\log\Ht(x)\ll \frac{uv^{1-\theta}}{w},\quad
 \#\cM_b\le Z^{\sigma\beta+o(1)},\quad
 \left(\sum_{x\in\cM_b}|r_x|\right)^2\le Z^{\sigma\beta+o(1)}.
 \label{eq:support}
\end{gather}
\end{lemma}
\begin{proof}
Since $\log\ell=v+w+k+O(1)\sim v$ uniformly over the blocks, the prime
number theorem and partial summation give
\begin{equation}\label{eq:blocksize}
 \#\cB_k\asymp e^ku,\qquad \sum_{\ell\in\cB_k}\ell^{-1}\sim 1/v,\qquad
 \sum_{\ell\in\cB_k}a_\ell^2\sim\frac{\alpha^2 u}{wk^2}.
\end{equation}
The two sums over the block indices are
\[
 \sum_{k=k_0}^J\frac1k=\sigma w-\log w+o(1),\qquad
 \sum_{k=k_0}^J\frac1{k^2}\sim v^{-\theta}.
\]
Multiplying by $\alpha\sqrt{u/(vw)}$ and $\alpha^2u/w$, respectively,
we obtain the asymptotics in \eqref{eq:primeweights}, since
$\Lambda_\theta(Z)=u/(wv^\theta)$. The definition in \eqref{eq:blocks}
also gives $a_\ell\ll w^{-1/2}$ and
$a_\ell\sqrt\ell\ge(\alpha/J)\sqrt{uv/w}\to\infty$.

For $x\in\cM_b$ we have $\log\Ht(x)\ll v\sum_{k=k_0}^J K_k\ll uv^{1-\theta}/w$.
To count the indices, write $n=\#\cB_k$ and $K=K_k$. Uniformly in $k$
we have $K\to\infty$ and $z=K/(bn)<1$. Each prime occurring in an
index has $b$ possible nonzero exponents. Hence for this block we have
\[
 \sum_{j=0}^{K} b^j\binom{n}{j}\le z^{-K}(1+bz)^n\le(ben/K)^K.
\]
Multiplying over the blocks yields
\begin{align*}
 \log\#\cM_b
 &\le\sum_{k=k_0}^J K_k\log\frac{be\,\#\cB_k}{K_k}\\
 &\le\frac{\beta u}{w}\sum_{k=k_0}^J
      \frac{k+2\log k+\log w+O(1)}{k^2}
 =(\sigma\beta+o(1))u .
\end{align*}
The terms other than $k$ in the numerator contribute
$O(1+\log w)=o(w)$ to the sum. By Cauchy--Schwarz,
\[
 \left(\sum_{x\in\cM_b}|r_x|\right)^2
 \le\#\cM_b\sum_{x\in\cM_b}r_x^2
 \le\#\cM_b\prod_{\ell\in\cP}(1+b a_\ell^2)
 \le\#\cM_b\,e^{bT}.
\]
As $T=o(u)$, this proves \eqref{eq:support}.
\end{proof}

\newpage
\subsection{The error from truncation}\label{sec:tails}
For either choice of the index set put
\[
 K(x,y)=\Ht(x/y)^{-1/2},\qquad
 \Hcal_b=\sum_{x,y\in\cU_b}r_xr_yK(x,y),\qquad
 \Hcal_b^+=\sum_{x,y\in\cU_b}|r_xr_y|K(x,y).
\]
The coefficients change sign, so we must compare the absolute
contribution of the pairs omitted on restricting to $\cM_b$ with
the full signed sum. To cover the different choice of primes in
Section~\ref{sec:short}, we begin with arbitrary weights satisfying
\begin{equation}\label{eq:common}
 \max_{\ell\in\cP}\log\ell\ll v,\quad \max a_\ell=o(1),\quad
 \min a_\ell\sqrt\ell\to\infty,\quad v=o(S),\quad vS=o(u).
\end{equation}
At $\ell$ the local factor of the kernel is
$\ell^{-|\nu_\ell(x)-\nu_\ell(y)|/2}$. Summing over the possible pairs
of exponents gives the factors $D_{b,\ell}$ for the signed sum and
$U_{b,\ell}$ for the sum of absolute values, where
\[
 D_{b,\ell}=1+b a_\ell^2-2b a_\ell/\sqrt\ell+
              2(b-1)a_\ell^2/\ell,\qquad
 U_{b,\ell}=D_{b,\ell}+4b a_\ell/\sqrt\ell .
\]
An absolute difference of $2$ occurs for the two pairs of opposite
nonzero exponents, which are possible only for $b=2$.
Since $D_{b,\ell}\ge1$ for sufficiently large $Z$,
\begin{equation}\label{eq:pos}
 1\le\Hcal_b=\prod_{\ell\in\cP}D_{b,\ell}
 \le\Hcal_b^+=\prod_{\ell\in\cP}U_{b,\ell}
 \le\Hcal_b\exp(4bS).
\end{equation}
Assign to $(x,y)$ the probability $|r_xr_y|K(x,y)/\Hcal_b^+$.
The product formula makes the pairs of exponents at distinct primes
independent. For a prescribed nonzero exponent at $\ell$, the
probability that $\nu_\ell(x)$ equals this exponent is
\begin{equation}\label{eq:probability}
 P_{b,\ell}=\frac{a_\ell^2+a_\ell/\sqrt\ell+(b-1)a_\ell^2/\ell}{U_{b,\ell}}
           =(1+o(1))a_\ell^2
\end{equation}
uniformly by \eqref{eq:common}. Let $I_\ell$ indicate either that the
exponent takes a prescribed nonzero value or that it is nonzero.
Its mean is $p_\ell=P_{b,\ell}$ or $bP_{b,\ell}$, respectively.
For $z_\ell>0$ and real $H$, Markov's inequality and independence give
\begin{equation}\label{eq:markov}
 \Pr\left(\sum_\ell I_\ell\log z_\ell\ge H\right)
 \le e^{-H}\prod_\ell(1+p_\ell(z_\ell-1))
 \le\exp\left(-H+\sum_\ell p_\ell(z_\ell-1)\right).
\end{equation}

\begin{lemma}\label{lem:tail}
For the blocks in \eqref{eq:blocks}, if $b\alpha^2<\beta$, there is
$\delta>0$ such that
\begin{equation}\label{eq:tail}
 \sum_{\substack{x,y\in\cU_b\\ x\notin\cM_b\ \mathrm{or}\ y\notin\cM_b}}
 |r_xr_y|K(x,y)
 \le 2J\Hcal_b\exp\big(4bS-\delta u/(wJ^2)\big).
\end{equation}
\end{lemma}
\begin{proof}
By Lemma~\ref{lem:size}, the weights satisfy \eqref{eq:common}.
Choose $z>1$ so close to $1$ that $\beta\log z>b\alpha^2(z-1)$.
To bound the probability of $\omega_k(x)>K_k$, we use \eqref{eq:markov}
with the indicator of a nonzero exponent. Take $H=K_k\log z$, $z_\ell=z$
on $\cB_k$ and $z_\ell=1$ elsewhere. By \eqref{eq:blocksize} and
\eqref{eq:probability}, the logarithm of this probability is at most
\[
 \big(-\beta\log z+b\alpha^2(z-1)+o(1)\big)\frac{u}{wk^2}
 \le-\delta\frac{u}{wk^2}
\]
for some fixed $\delta>0$, uniformly for $k_0\le k\le J$.
The integer part in $K_k$ is harmless since $u/(wJ^2)\sim uw/v^2\to\infty$.
We sum over the blocks and both indices and then use \eqref{eq:pos}.
\end{proof}

\newpage
\section{Quadratic characters of conductor \texorpdfstring{$8p$}{8p} under GRH}\label{sec:quad}
We assume GRH throughout this section, as in Theorem~\ref{thm:main}.
We take $Z=X$ in Section~\ref{sec:blocks} and write $V=\Phi(X)=\sqrt{uw/v}$.
Let $\EX$ and $\Prob$ denote expectation and probability with respect
to the uniform measure on $\cP_X$. Here $\ell$ always denotes an odd prime.

\subsection{A weighted upper bound for the logarithm}
Let $Y=\exp(u^{3/4})$ and put
\begin{equation}\label{eq:polynomial}
 b_\ell=\ell^{-1/2-1/\log Y}\frac{\log(Y/\ell)}{\log Y}
 \quad(\ell\le Y),\qquad
 P_p=\sum_{\ell\le Y} b_\ell\chiP(\ell).
\end{equation}
For $L_p>0$, the logarithmic bound of Gao and Zhao
\cite[Lemma~2.6]{GZ2} gives, uniformly in $p\in\cP_X$,
\begin{equation}\label{eq:logbound}
 \log L_p\le P_p+\tfrac12\log\log Y+\frac{\log X}{\log Y}+O(1)
          =P_p+o(V).
\end{equation}
Here $v+u^{1/4}=o(V)$ and the prime $2$ contributes nothing. The Euler
product is positive on $(1,\infty)$, and GRH rules out real zeros in
$(1/2,1]$. Hence $L_p\ge0$ by continuity for every $p\in\cP_X$.

Fix $0<\theta<1$, let $\sigma=1-\theta$, and take
$0<\alpha^2<\beta<1/(4\sigma)$ with $\alpha>0$.
With the weights in \eqref{eq:blocks} take $b=1$, write
$\cU=\cU_1$, $\cM=\cM_1$ and put $a_\ell=0$ outside $\cP$.
As in Gao \cite[Section~3]{Gao}, the resonator is supported on
squarefree integers. We take negative coefficients at the primes in the
support and set
\begin{equation}\label{eq:resonator}
 R_p=\sum_{m\in\cM}r_m\chiP(m),\qquad
 r_m=\prod_{\ell\mid m}(-a_\ell).
\end{equation}
\begin{proposition}\label{prop:target}
For the resonator \eqref{eq:resonator}, as $X\to\infty$,
\begin{align}
 A:=\EX[L_pR_p^2]&\gg u,\qquad
 \frac{\EX[L_pR_p^2P_p]}{A}=-(2\sigma\alpha+o(1))V, \label{eq:ratio}\\
 \EX[R_p^4]&\le\exp\big(O(\Lambda_\theta(X))\big). \label{eq:fourth}
\end{align}
The implied constants may depend on $\alpha,\beta,\theta$.
\end{proposition}

\begin{proof}[Proof of Theorem~\ref{thm:main} assuming Proposition~\ref{prop:target}]
Since $c^2<\sigma$, we may choose
\[
 \frac{c}{2\sigma}<\alpha<\sqrt\beta<\frac{1}{2\sqrt\sigma}.
\]
Put $\eta=e^{-cV}$ and define $f_\eta(t)=t\log(\eta/t)$ for $t>0$,
with $f_\eta(0)=0$. We use \eqref{eq:logbound} only for $L_p>0$,
multiplying it by $L_pR_p^2$ before averaging. The remaining primes
contribute zero, so \eqref{eq:ratio} gives
\[
 \EX[R_p^2 f_\eta(L_p)]\ge (2\sigma\alpha-c+o(1))VA.
\]
The function $f_\eta$ is positive precisely on $(0,\eta)$ and attains
its maximum $\eta/e$ there. Writing $\cS=\{p\in\cP_X:0<L_p<\eta\}$,
we obtain by Cauchy--Schwarz
\[
 VA\ll_{c,\theta}\eta\,\EX[\1_{\cS}R_p^2]
 \le\eta\,\Prob(\cS)^{1/2}\EX[R_p^4]^{1/2}.
\]
Using the fourth moment bound, we conclude that
\[
 \Prob(\cS)\gg_{c,\theta}\frac{V^2A^2}{\eta^2\EX[R_p^4]}
 \ge\exp\big(-O_{c,\theta}(\Lambda_\theta(X))\big).
\]
Since $\#\cP_X\sim X/(8u)$ and $\log u=o(\Lambda_\theta(X))$, this gives \eqref{eq:main}.
\end{proof}

\newpage
\subsection{A uniform twisted first moment}\label{sec:moment}
Products of indices in \eqref{eq:resonator} need not be bounded by a
fixed power of $X$. We therefore require a uniform error term even
when the squarefree part of the twist exceeds the effective length
of the sum in \eqref{eq:quad-afe}.

\begin{lemma}\label{lem:twist}
Suppose that $t$ is odd, $\log t\le u^2$, and every prime dividing $t$ is
at most $Y$. For $0<\eps<1/4$, uniformly in such $t$,
\begin{equation}\label{eq:moment}
 \EX[L_p\chiP(t)]=\frac{H-\half\log r}{\sqrt r}
                  +O_\eps(X^{-1/4+\eps}),\qquad r=\kappa(t),
\end{equation}
where $H=\tfrac14\EX[\log p]+C_*=\tfrac14u+O(1)$ and $C_*$ is an absolute
constant.
\end{lemma}

\begin{proof}
The approximate functional equation \cite[Lemma~2.2]{SoundNV} gives
\begin{equation}\label{eq:quad-afe}
 L_p=2\sum_{\substack{n\ge1\\ n\ {\rm odd}}}\frac{\chiP(n)}{\sqrt n}
 U\left(\frac{n}{\sqrt p}\right),\qquad
 U(y)=\frac1{2\pi i}\int_{(2)} W(s)y^{-s}\frac{ds}{s},
\end{equation}
where $\int_{(a)}$ is taken upwards on $\Re s=a$ and
\[
 W(s)=\left(\frac8\pi\right)^{s/2}
       \frac{\Gamma(1/4+s/2)}{\Gamma(1/4)}.
\]
By Mellin inversion, $U(y)=\Gamma(1/4,\pi y^2/8)/\Gamma(1/4)$ in terms
of the upper incomplete gamma function. Hence $U$ decreases from $1$ to
$0$, and the terms with $n>N=X^{1/2}u^2$ contribute $O(X^{-10})$
uniformly in $p$.

Suppose first that $n\le N$ and $nt$ is not a square. For odd $n$,
$\chiP(nt)=(\frac8{nt})(\frac p{nt})$ is a constant times a nonprincipal
character of $p$ modulo $nt$. No prime in $\cP_X$ divides $nt$, since
$\max(N,Y)<X/8$. Thus we may replace the character by the primitive
one inducing it. The prime number theorem under GRH
\cite[Theorem~5.15]{IK}, in the form given in \cite[(2.3)]{GZ1}, yields
\begin{equation}\label{eq:prime}
 \sum_{p\in I} \chiP(nt)\log p
 \ll X^{1/2}\log^2(2Xnt)\ll X^{1/2}u^4
\end{equation}
for every subinterval $I$ of $(X/8,X/4]$, with the sum over primes.
Partial summation removes $\log p$ and inserts the monotone weight
$U(n/\sqrt p)$, which is at most one. As $\#\cP_X\asymp X/u$,
the contribution of the nonsquares to the average is
\[
 \ll X^{-1/2}u^4\sum_{n\le N}n^{-1/2}\ll X^{-1/4}u^5.
\]
If $nt$ is a square, then $n=rj^2$ with $j$ odd and $\chiP(nt)=1$
for $n\le N$. Extending the diagonal sum to all odd $j$ introduces an
error of $O(X^{-10})$. Writing $\Zodd(z)=(1-2^{-z})\zeta(z)$, we obtain
\[
 \frac{2}{\sqrt r}\sum_{j\ {\rm odd}}\frac{U(rj^2/\sqrt p)}{j}
 =\frac{1}{\sqrt r}\frac1{2\pi i}\int_{(2)}
 2\Zodd(1+2s)W(s)\left(\frac{\sqrt p}{r}\right)^s\frac{ds}{s}.
\]
Shifting the contour to $\Re s=-1/2+\eps$, we cross only the double
pole at $0$. The expansion $2\Zodd(1+2s)W(s)=1/(2s)+C_*+O(s)$ gives
a residue contribution of $r^{-1/2}(\tfrac14\log p-\half\log r+C_*)$.
On the new line the factor depending on $p,r$ has modulus
\[
 r^{-1/2}(\sqrt p/r)^{-1/2+\eps}=p^{-1/4+\eps/2}r^{-\eps}.
\]
Stirling's formula and the polynomial growth of $\zeta$ in fixed
vertical strips therefore bound the integral by
$O_\eps(X^{-1/4+\eps/2}r^{-\eps})$, even when $r>N$.
Averaging this contribution gives \eqref{eq:moment}.
\end{proof}

\newpage
\subsection{The fourth moment and the diagonal sums}\label{sec:products}
To control the total error in Lemma~\ref{lem:twist} we keep the
indices in $\cM$ until we have averaged over primes. We shall then
extend the diagonal sums to $\cU$.

\begin{lemma}\label{lem:fourth}
For $R_p$ defined by \eqref{eq:resonator}, we have $\EX[R_p^4]\le\exp(O(\Lambda_\theta(X)))$.
\end{lemma}
\begin{proof}
In the expansion of $R_p^4$ write $t=m_1m_2m_3m_4$, where $m_j\in\cM$.
By \eqref{eq:support}, $\log t\ll uv^{1-\theta}/w\le u^2$ for large $X$,
and the prime factors of $t$ are at most $Y$. For nonsquare $t$ we
may apply \eqref{eq:prime} with $n=1$. Partial summation bounds the
total contribution of these terms in absolute value by
\[
 X^{-1/2+o(1)}\left(\sum_{m\in\cM}|r_m|\right)^4
 \le X^{-1/2+2\sigma\beta+o(1)}=o(1).
\]
When $t$ is a square, each prime occurs in zero, two or four of the $m_j$.
The four coefficients have nonnegative product, so we can drop
the block restrictions. By \eqref{eq:primeweights},
\[
 \EX[R_p^4]\le \prod_{\ell\in\cP}(1+6a_\ell^2+a_\ell^4)+o(1)
 \le\exp(O(\Lambda_\theta(X))).\qedhere
\]
\end{proof}

To account for the logarithm in the main term, put $s_0=1/2$ and
define a linear functional on functions holomorphic at $s_0$ by
\[
 \mathcal D f=Hf(s_0)+\half f'(s_0).
\]
In particular, $\mathcal D(r^{-s})=(H-\half\log r)/\sqrt r$.
For a subset $\mathcal A\subseteq\cU$ define
\begin{align*}
 F_{\mathcal A}(s)&=\sum_{m,n\in\mathcal A}r_mr_n\kappa(mn)^{-s},\\
 T_{\mathcal A}(s)&=\sum_{\ell\le Y}b_\ell
          \sum_{m,n\in\mathcal A}r_mr_n\kappa(mn\ell)^{-s}.
\end{align*}
All twists $mn$ and $mn\ell$ with $m,n\in\cM$ and $\ell\le Y$ satisfy
the hypotheses of Lemma~\ref{lem:twist}. Indeed,
$\log(mn\ell)\ll uv^{1-\theta}/w+u^{3/4}=o(u^2)$ and $\max\cP<Y$. Thus, with
$B=\EX[L_pR_p^2P_p]$, we have
\begin{equation}\label{eq:apply}
 A=\mathcal D F_{\cM}+o(1),\qquad B=\mathcal D T_{\cM}+o(1).
\end{equation}
To bound the error, choose $0<\eps<1/4-\sigma\beta$. By \eqref{eq:support}
and $\sum b_\ell\ll\sqrt Y$, the combined error is
\[
 \ll_\eps X^{-1/4+\eps}
       \left(1+\sum_{\ell\le Y}b_\ell\right)
       \left(\sum_{m\in\cM}|r_m|\right)^2
 \le X^{-1/4+\eps+\sigma\beta+o(1)}=o(1).
\]
Thus the same condition $\sigma\beta<1/4$ suffices here and in the fourth moment.

For $s$ close to $s_0$, let
\begin{align}
 D_\ell(s)&=1+a_\ell^2-2a_\ell\ell^{-s},
     &F(s)&=\prod_{\ell\in\cP}D_\ell(s),\label{eq:local}\\
 G(s)&=\sum_{\ell\le Y}b_\ell
    \frac{(1+a_\ell^2)\ell^{-s}-2a_\ell}{D_\ell(s)}. \notag
\end{align}
The unrestricted sums satisfy $F_{\cU}=F$ and $T_{\cU}=FG$.
In the first product the two ways a prime can divide just one index
contribute $-2a_\ell\ell^{-s}$. Inserting $\ell$ changes the parity of
its exponent in $mn$, so the factor $D_\ell(s)$ becomes
$(1+a_\ell^2)\ell^{-s}-2a_\ell$. The same formula holds outside
$\cP$, where $a_\ell=0$.

\newpage
\subsection{The weighted mean of the prime sum}\label{sec:finish}
\begin{proof}[Proof of Proposition~\ref{prop:target}]
Lemma~\ref{lem:fourth} gives \eqref{eq:fourth}. For the quotient
in \eqref{eq:ratio}, recall that $F(s_0)=\Hcal_1$ by \eqref{eq:bridge}.
Since $\alpha^2<\beta$, Lemma~\ref{lem:tail} bounds the error in
replacing $F_{\cM}(s_0)$ by $F(s_0)$. In $T_{\cM}$ the extra prime
$\ell$ changes the kernel by a factor of at most $\sqrt\ell$, since
$\kappa(mn\ell)$ is either $\ell\kappa(mn)$ or $\kappa(mn)/\ell$.
The sum over this prime introduces a factor of at most
$\sum_{\ell\le Y}b_\ell\sqrt\ell\le Y$. Even on the full set $\cU$ we have
$\log(mn\ell)\le2\sum_{\ell'\in\cP}\log\ell'+\log Y\ll u^3$,
since $\max\cP\le u^{2+o(1)}$. Applying $\mathcal D$ multiplies the absolute
bound by at most $O(u^3)$. Thus
\[
 \big|\mathcal D(F_{\cM}-F)\big|+\big|\mathcal D(T_{\cM}-FG)\big|
 \ll u^3YJ F(s_0)\exp\big(4S-\delta u/(wJ^2)\big)=o(F(s_0)),
\]
since $u/(wJ^2)\sim uw/v^2$ and
\[
 \frac{4S+\log(u^3YJ)}{u/(wJ^2)}
 \ll \frac{v^2}{uw}\left(\sqrt{uw/v}+u^{3/4}+v\right)=o(1).
\]
Writing $F,F',G,G'$ for the values at $s_0$, we conclude from
\eqref{eq:apply} and $F\ge1$ that
\begin{equation}\label{eq:mainmom}
 A=HF+\half F'+o(F),\qquad
 B=HFG+\half F'G+\half FG'+o(F).
\end{equation}
By logarithmic differentiation and $\log\ell\ll v$ on $\cP$,
\[
 0\le\frac{F'}F=\sum_{\ell\in\cP}
 \frac{2a_\ell\log\ell}{\sqrt\ell\,D_\ell(s_0)}
 \ll v S\ll vV=o(u).
\]
Hence $A\sim u F/4$. In \eqref{eq:mainmom} the terms containing the
derivative of the first product cancel when we subtract $GA$ from $B$.
Dividing through by the first moment gives
\begin{equation}\label{eq:cancel}
 \frac BA=G+\frac{FG'}{2A}+o\left(\frac{1+|G|}{u}\right).
\end{equation}
In particular, the logarithm of the squarefree part in \eqref{eq:moment}
does not contribute a term in $F'/F$ to the quotient.

Uniformly for $\ell\le Y$ we have $D_\ell(s_0)=1+o(1)$.
For $\ell\in\cP$ we also have $b_\ell=(1+o(1))/\sqrt\ell$ because
$\log\ell\ll v=o(\log Y)$. It follows that
\begin{align*}
 G
 &=\sum_{\ell\le Y}\frac{b_\ell(1+a_\ell^2)}{\sqrt\ell\,D_\ell(s_0)}
   -2\sum_{\ell\in\cP}\frac{b_\ell a_\ell}{D_\ell(s_0)}\\
 &=O(\log\log Y)-(2+o(1))S=-(2\sigma\alpha+o(1))V.
\end{align*}
The first sum is bounded by Mertens' estimate for the sum of reciprocal
primes. For the last equality we used \eqref{eq:primeweights} and
$\log\log Y=o(V)$. To estimate $G'$, observe that
\[
 \frac{d}{dt}\frac{(1+a^2)t-2a}{1+a^2-2at}
 =\frac{(1-a^2)^2}{(1+a^2-2at)^2}.
\]
At $a=a_\ell$, $t=\ell^{-1/2}$, the right side is uniformly bounded.
Thus $|G'|\ll\sum_{\ell\le Y}(\log\ell)/\ell\ll\log Y=o(u)$.
Substituting in \eqref{eq:cancel} yields \eqref{eq:ratio}.
\end{proof}

The factor two in $-2S$ reflects the two ways a prime can divide
exactly one of $m,n$. For prime conductors the same term occurs in the
logarithm of a quotient of Euler products.

\newpage
\section{Primitive characters of prime conductor}\label{sec:twists}
We now work unconditionally. Let $Q<q\le2Q$ with $q$ prime and fix
$d\in\{0,1\}$. Take $Z=Q$ in Section~\ref{sec:blocks}. We estimate
two twisted moments both on average over $q$ and for a single prime.

\subsection{Two twisted moments}
For a function $f$ on the characters modulo $q$, write
\[
 \E f=\frac{2}{q-1}\sum_{\chi\in\mathcal X_d(q)}f(\chi).
\]
For coprime positive integers $h,k$ prime to $q$, write
$\chi(h/k)=\chi(h)\overline{\chi(k)}$. We define $E_j(q;h,k)$,
suppressing the dependence on $d$, by
\begin{align}
 \E[\Lc\chi(h/k)]&=\frac{\1_{h=1}}{\sqrt k}+E_1(q;h,k),\label{eq:first}\\
 \E[|\Lc|^2\chi(h/k)]&=
 \frac{\log q+C_d-\log(hk)}{\sqrt{hk}}+E_2(q;h,k),\label{eq:second}
\end{align}
where $C_d=2\gamma-\log\pi+(\Gamma'/\Gamma)(1/4+d/2)
=\gamma-\log(8\pi)-(-1)^d\pi/2$.

\begin{lemma}\label{lem:twisted}
Let $h,k$ be coprime positive integers that may depend on $Q$ but
are fixed for $Q<q\le 2Q$. Assume $\log(hk)\le u^2$ and that each
prime factor of $hk$ is at most $Q$. Uniformly for $j=1,2$,
\begin{equation}\label{eq:average}
 \sum_{\substack{Q<q\le2Q\\q\ {\rm prime}}}|E_j(q;h,k)|
 \le Q^{1/2+o(1)} .
\end{equation}
For a single prime $q$ with $4hk\le q$ we also have
\begin{equation}\label{eq:fixed}
 |E_1(q;h,k)|+|E_2(q;h,k)|
 \ll \sqrt{(h+k)/q}\,\log q .
\end{equation}
\end{lemma}
\begin{proof}
For $q\nmid ab$, orthogonality gives
\begin{equation}\label{eq:orth}
 \E\chi(a/b)=
 \1_{q\mid a-b}+(-1)^d\1_{q\mid a+b}-\frac{2\1_{d=0}}{q-1}.
\end{equation}
The finite Hurwitz expansion \cite[Eq.~25.15.3]{DLMF} and the identity
$\zeta(\half,x)=x^{-1/2}+O(1)$ for $0<x\le1$ give
\[
 \E[\Lc\chi(h/k)]
 =\sum_{1\le a<q}\frac{\1_{q\mid ah-k}+(-1)^d\1_{q\mid ah+k}}{\sqrt a}
 +O(q^{-1/2}).
\]
Each congruence selects one residue class. The principal character
removed from the even family satisfies
$L(\half,\chi_0)=(1-q^{-1/2})\zeta(\half)=O(1)$.
Since the fraction is reduced, $ah=k$ is possible only for $h=1$ and $a=k$.
If $k\ge q$, the omitted main term is $O(q^{-1/2})$.
Every nonzero $ah\pm k$ with $a\le 2Q$ has $O(u)$ prime divisors
exceeding $Q$, since the logarithm of its absolute value is $O(u^2)$.
Summing $a^{-1/2}$ proves \eqref{eq:average} for $j=1$.
When $4hk\le q$, each off-diagonal term has $a\ge(q-k)/h$,
which gives the first bound in \eqref{eq:fixed}. The second follows
from Bettin \cite[Corollary~2, Eq.~(1.10)]{Bettin} on multiplying
his sum over characters of a given parity by $2/\sqrt q$.

For \eqref{eq:average} with $j=2$ we use the approximate functional
equation of Young \cite[Lemma~2.1]{Young}. For primitive $\chi$ of
parity $d$ it reads
\begin{equation}\label{eq:afe}
 |L_\chi|^2=2\sum_{a,b\ge1}
 \frac{\chi(a)\overline{\chi(b)}}{\sqrt{ab}}\,
 W_d(ab/q).
\end{equation}

\newpage
\noindent Here $W_d(x)$ is the inverse Mellin transform of $K_d(s)/s$
on $\Re s=1$. With $z_d=1/4+d/2$, we take
\[
 K_d(s)=\pi^{-s}e^{s^2}\cos^2(\pi s)
       \frac{\Gamma(z_d+s/2)^2}{\Gamma(z_d)^2}.
\]
The cosine factor cancels the poles of the gamma factor. We have
$K_d(0)=1$, and shifting the contour gives $W_d(x)\ll_A(1+x)^{-A}$
for every fixed $A>0$. Applying \eqref{eq:orth} to the twisted average of
\eqref{eq:afe} with $q\nmid ab$ gives the congruences
$ah\equiv\pm bk\bmod q$. Equality is possible only for the positive
sign, in which case coprimality gives $a=kj$ and $b=hj$. By rapid
decay we may restore the multiples of $q$ in the $j$-sum with error
$O_A(Q^{-A})$. The diagonal is therefore
\[
 \frac{1}{\sqrt{hk}}\frac{1}{2\pi i}\int_{(1)}
     2\zeta(1+2s)K_d(s)\left(\frac{q}{hk}\right)^s\frac{ds}{s}
 +O_A(Q^{-A}).
\]
The residue at $0$ gives the main term in \eqref{eq:second}, since
$K_d'(0)=-\log\pi+(\Gamma'/\Gamma)(z_d)$. We shift to $\Re s=-1/2$.
For $d=0$ the factor $\cos^2(\pi s)$ cancels the double pole there.
The new integral is uniformly $O(q^{-1/2})$ because
$(hk)^{-1/2}(q/(hk))^{-1/2}=q^{-1/2}$.

We truncate the off-diagonal sum at $ab\le Q^2$ with negligible error.
Every nonzero $ah\pm bk$ has at most $O(u)$ prime divisors
in $(Q,2Q]$. Summing first over these divisors gives
\[
 \sum_{Q<q\le2Q}^{\rm prime}
 |\text{off-diagonal contribution}|
 \ll u\sum_{a,b\ge1}
 \frac{(1+ab/(2Q))^{-2}}{\sqrt{ab}}\ll \sqrt Q\,u^2.
\]
For the last bound we split $ab$ into dyadic intervals and use
$\sum_{n\le Y}\tau(n)\ll Y\log(2Y)$. The principal character term
in \eqref{eq:orth} contributes $O(Q^{-1/2}u)$ per prime by the same
estimate. This proves \eqref{eq:average}.
\end{proof}

\subsection{A lower bound for the number of small values}\label{sec:detect}
Let $\cP$ be a finite set of primes at most $Q$ and use the notation
of Section~\ref{sec:blocks} with $b=2$. We shall choose a subset
$\cM\subseteq\cU=\cU_2$. Since $r_x$ contains one factor $-a_\ell$ for
each prime dividing the numerator or denominator of $x$, the sum
over the full set factors as
\[
 \sum_{x\in\cU}r_x\chi(x)
 =\prod_{\ell\in\cP}\left(1-a_\ell\chi(\ell)-a_\ell\overline{\chi(\ell)}\right).
\]
We restrict the sum before averaging over characters. Write
\[
 R_\chi=\sum_{x\in\cM}r_x\chi(x),\quad
 A=\E[\Lc|R_\chi|^2],\quad B=\E[|\Lc|^2|R_\chi|^2],\quad
 D=\E[|R_\chi|^4].
\]
Suppose that $A\ne0$ and put $t=2B/|A|$. The terms with $|L_\chi|\ge t$
contribute at most $B/t=|A|/2$ in absolute value to $A$, and those
with $L_\chi=0$ contribute nothing. Applying Cauchy--Schwarz to the
remaining terms gives
\begin{equation}\label{eq:count}
 \frac{|A|}{2}\le t\left(\frac{2N_d(q,t)}{q-1}D\right)^{1/2},
 \qquad N_d(q,t)\ge\frac{(q-1)|A|^2}{8t^2D}.
\end{equation}
In particular we need no information about the phase of $L_\chi$.

Since $A\ne0$ implies $B>0$, the threshold $t$ is positive. Its size
depends on the difference between the diagonals in \eqref{eq:first}
and \eqref{eq:second}. A pair contributes to the first only if $y/x$
is an integer. Every pair contributes to the second. The extra pairs
give rise to the same exponent $-2S$ as in the quadratic family.

\newpage
\subsection{The diagonal sums and their truncation}\label{sec:rational}
Assume \eqref{eq:common}. For $x/y=h/k$ in lowest terms put
\[
 J_1(x,y;s)=\1_{h=1}k^{-s},\qquad J_2(x,y;s)=(hk)^{-s}.
\]
These are the kernels in the two main terms of \eqref{eq:first} and
\eqref{eq:second}. Summing over all pairs, we obtain
\begin{align}
 F_j(s)&=\sum_{x,y\in\cU}r_xr_y J_j(x,y;s)\notag\\
 &=\prod_{\ell\in\cP}
 \left(1+2a_\ell^2-2j a_\ell\ell^{-s}+j a_\ell^2\ell^{-2s}\right)
 \qquad(j=1,2).\label{eq:factors}
\end{align}
The three pairs of equal exponents contribute $1+2a_\ell^2$.
For $J_1$ there are also two pairs with $\nu_\ell(y)-\nu_\ell(x)=1$
and one with difference $2$. In $J_2$ each of these pairs occurs in
both orders, giving an extra factor of $2$ in their contribution.

Write $F_j=F_j(\half)$ and $J_j=J_j(x,y;\half)$.
By \eqref{eq:common}, the local factors at $\half$ are at least one for
large $Q$ and are uniformly $1+o(1)$. We obtain
\begin{equation}\label{eq:gain}
 \log(F_2/F_1)=-(2+o(1))S,\qquad
 |F_2'(\half)|/F_2\ll v S=o(u).
\end{equation}
For the first estimate, apply the mean value theorem to the logarithm
at the two local factors. Their difference is
$-2a_\ell/\sqrt{\ell}+a_\ell^2/\ell$. Logarithmic differentiation of the
second product gives the other estimate.

Since $J_2(x,y;\half)=K(x,y)$ and $F_2=\Hcal_2$ in the notation of
Section~\ref{sec:tails}, we can use the estimates there to check the
following condition on the omitted terms. For each fixed $A_0>0$ we require
\begin{equation}\label{eq:discard}
 \sum_{\substack{x,y\in\cU\\ x\notin\cM\ \mathrm{or}\ y\notin\cM}}
 |r_xr_y| J_2(x,y;\half)=o(u^{-A_0} F_2).
\end{equation}

For the first two moments write
\[
 \Delta_j(q)=\sum_{x,y\in\cM}|r_xr_y|\,|E_j(q;h,k)|,\qquad
 h/k=x/y\ \text{in lowest terms},\qquad j=1,2.
\]
For the fourth moment let $\mathbf x=(x_1,x_2,x_3,x_4)\in\cM^4$ and write
$m/n=x_1x_2/(x_3x_4)$ in lowest terms. Put
\[
 \Delta_4(q)=\sum_{\substack{\mathbf x\in\cM^4\\ m\ne n}}
 |r_{x_1}r_{x_2}r_{x_3}r_{x_4}|
 \left(\1_{q\mid m-n}+\1_{q\mid m+n}\right).
\]

\begin{proposition}\label{prop:count}
Suppose \eqref{eq:common} and \eqref{eq:discard} hold. If
$\Delta_1(q)+\Delta_2(q)\le 1/u$ and $\Delta_4(q)\le1$, then
$t=2B/|A|$ is well defined for large $Q$ and
\begin{equation}\label{eq:result}
 \log t=-(2+o(1))S,\qquad N_d(q,t)\gg q\exp(-O(T)).
\end{equation}
\end{proposition}
\begin{proof}
On $\cU^2$ we have $0\le J_1\le J_2$ and
$\log(hk)\le2\sum_{\ell\in\cP}\log\ell\le u^{O(1)}$ by \eqref{eq:common}.
Hence \eqref{eq:discard} allows us to complete both diagonal sums,
including the term weighted by $\log(hk)$, with error $o(F_2)$.
By \eqref{eq:first}, \eqref{eq:second} and \eqref{eq:gain},
\[
 A=(1+o(1))F_1,\qquad
 B=(\log q+C_d)F_2+F_2'(\half)+o(F_2)\sim uF_2.
\]
The derivative accounts for the weight $-\log(hk)$. Since $F_1,F_2\ge1$
and $\log u=o(S)$, taking logarithms gives the estimate for $\log t$.

\newpage
To bound $D$ from above we may include the principal character if
$d=0$. Orthogonality then gives a contribution of at most $\Delta_4(q)$
from $m\ne n$. For $m=n$ we take absolute values and extend the sum to
$\cU^4$. The factor at $\ell$ is the constant coefficient of
$(1+a_\ell(z+z^{-1}))^4$, so
\[
 D\le\Delta_4(q)+\prod_{\ell\in\cP}(1+12a_\ell^2+6a_\ell^4)
 \ll\exp(O(T)).
\]
The lower bound follows from \eqref{eq:count}, since $|A|\ge1/2$ and $t<1$.
\end{proof}

\subsection{Almost all prime conductors}\label{sec:long}
To average the errors over $q$, put $M_1=\sum_{x\in\cM}|r_x|$. By Cauchy--Schwarz,
\begin{equation}\label{eq:norm}
 M_1^2\le \#\cM\prod_{\ell\in\cP}(1+2a_\ell^2)\le\#\cM\, e^{2T}.
\end{equation}
Suppose the support and weights are independent of $q$ in $(Q,2Q]$
and $\max_{x\in\cM}\log\Ht(x)\le u^2/4$. For each parity we have
\begin{equation}\label{eq:primeerrors}
 \sum_{Q<q\le2Q}^{\rm prime}(\Delta_1(q)+\Delta_2(q)+\Delta_4(q))
 \le Q^{1/2+o(1)} M_1^2+Q^{o(1)} M_1^4 .
\end{equation}
Indeed, \eqref{eq:average} applies to every pair. In the fourth moment,
when $m\ne n$ each of $m\pm n$ has $O(u)$ prime divisors in this interval.
For this it suffices that $\log|m\pm n|=O(u^2)$ for nonzero $m\pm n$,
which follows from the bounds on the four quantities $\log\Ht(x_i)$.

\begin{proof}[Proof of Theorem~\ref{thm:almost}]
Put $\sigma=1-\theta$. The restriction on $\theta$ is equivalent,
for $0<\theta<1$, to $c^2/\sigma<\min\{1,c^2+2\eps\}$. We may therefore choose
\[
 \frac{c^2}{2\sigma}<\sigma\beta<
 \min\left(\frac12,\frac{c^2}{2}+\eps\right),\qquad
 \frac{c}{2\sigma}<\alpha<\sqrt{\frac{\beta}{2}}.
\]
Use \eqref{eq:blocks} with $Z=Q$ and $\cM=\cM_2$.
By Lemma~\ref{lem:size}, condition \eqref{eq:common} holds and
\[
 S\sim\sigma\alpha\Phi(Q),\quad T\sim\alpha^2\Lambda_\theta(Q),\quad
 M_1^2\le Q^{\sigma\beta+o(1)},\quad
 \max_{x\in\cM}\log\Ht(x)\ll \frac{uv^{1-\theta}}{w}.
\]
In particular \eqref{eq:primeerrors} applies for large $Q$. Since
$2\alpha^2<\beta$, Lemma~\ref{lem:tail} gives
\[
 \sum_{\substack{x,y\in\cU\\x\notin\cM\ \mathrm{or}\ y\notin\cM}}
 |r_xr_y|J_2(x,y;\half)
 \le 2JF_2\exp(8S-\delta u/(wJ^2))=o(u^{-A_0}F_2)
\]
for every $A_0>0$, because $u/(wJ^2)\sim uw/v^2$ dominates $S+\log u$.

For each parity, \eqref{eq:primeerrors} bounds the sum of the three
errors over all primes in the interval by
\[
 Q^{1/2+\sigma\beta+o(1)}+Q^{2\sigma\beta+o(1)}
 \le Q^{1/2+\sigma\beta+o(1)}.
\]
We exclude the primes for which the sum of the three errors exceeds
$1/u$ for either parity. The number excluded is at most $2u$ times
the last bound, hence at most $Q^{(1+c^2)/2+\eps}$ for all sufficiently
large $Q$, since $\sigma\beta<c^2/2+\eps$. For every remaining prime,
Proposition~\ref{prop:count} gives $\log t=-(2\sigma\alpha+o(1))\Phi(q)$
uniformly over these primes and both parities. Since $2\sigma\alpha>c$ and
$\Lambda_\theta(Q)\sim\Lambda_\theta(q)$, the assertion follows
from \eqref{eq:result} by increasing the threshold.
\end{proof}

\newpage
\subsection{Every sufficiently large prime conductor}\label{sec:short}
\begin{proof}[Proof of Theorem~\ref{thm:all}]
Fix a sufficiently large prime $q$ and put $Q=q/2$. First choose
$c/2<\alpha<1/2$ and then fix $B_0>2$ so large that
\[
 2\alpha(1-B_0^{-1})>c,\qquad
 2\alpha^2(1+B_0^{-2})<1/2.
\]
Put $\rho=\alpha^2$ and $\lambda=\rho(1-2B_0^{-2})$. We now use the primes and weights
\[
 \cP=\{\ell\text{ prime}:u<\ell\le u^{B_0}\},\qquad
 a_\ell=\frac{\alpha\sqrt{uv}}{\sqrt\ell\log\ell}.
\]
Writing $\omega(x)=\#\{\ell:\nu_\ell(x)\ne0\}$, we take
\begin{equation}\label{eq:shortset}
 \cM=\{x\in\cU:\num(x)\le Q^\rho,\ \den(x)\le Q^\rho,\
                     \omega(x)\ge\lambda u/v\}.
\end{equation}
Partial summation over the primes gives
$\sum_{\ell\in\cP}1/\ell=\log B_0+o(1)$ and, for $j=1,2$,
\[
 \sum_{\ell\in\cP}\frac{1}{\ell(\log\ell)^j}
 \sim \frac{1-B_0^{-j}}{jv^j}.
\]
In particular \eqref{eq:common} holds, and
\begin{equation}\label{eq:shortS}
 S\sim\alpha(1-B_0^{-1})\sqrt{u/v},\quad
 2T\sim\rho(1-B_0^{-2})u/v,\quad
 \sum_\ell a_\ell^2\log\ell\sim\rho(1-B_0^{-1})u .
\end{equation}

To estimate the probability that the numerator exceeds the bound in
\eqref{eq:shortset}, apply \eqref{eq:markov} with $b=2$,
$I_\ell=\1_{\nu_\ell(x)=1}$, $z_\ell=\ell^{\delta/v}$ and
$H=\delta\rho u/v$. For small fixed $\delta>0$ we have
$z_\ell-1\le(\delta/v)e^{\delta B_0}\log\ell$, so the logarithm of
this probability is at most
\[
 \frac{\delta\rho u}{v}\left(-1+e^{\delta B_0}(1-B_0^{-1})+o(1)\right).
\]
For sufficiently small $\delta$ the expression in parentheses is bounded
above by a negative constant. By symmetry the same bound holds for the
denominator. For the event $\omega(x)<\lambda u/v$ we take $z_\ell=z<1$
and $H=(\lambda u/v)\log z$. Multiplication by $\log z<0$ reverses the
inequality, so \eqref{eq:markov} bounds the logarithm of this probability by
\[
 \frac{u}{v}\left(-\lambda\log z+(z-1)\rho(1-B_0^{-2})+o(1)\right).
\]
For fixed $z$ sufficiently close to $1$ from below, the expression in
parentheses is strictly negative since $\lambda<\rho(1-B_0^{-2})$.
Applying these bounds to both indices gives \eqref{eq:discard} by
\eqref{eq:pos} and $S=o(u/v)$.

The lower bound on $\omega(x)$ keeps the support small.
Put $K=\lceil\lambda u/v\rceil$ and $C=2\sum_{\ell\in\cP}1/\ell$.
For every squarefree height with $j$ prime factors there are at most
$2^j$ choices of $x$, according to how the primes are divided between
the numerator and denominator. Giving these indices weight
$Q^{2\rho}/\Ht(x)\ge1$, we obtain
\[
 \#\cM\le Q^{2\rho}\sum_{j\ge K}\frac{C^j}{j!}
 \le 2Q^{2\rho}\frac{C^K}{K!}\le Q^{2\rho-\lambda+o(1)}.
\]
Here $C=2\log B_0+o(1)$, so the ratio of successive terms is at most
$C/(K+1)=o(1)$. For the last inequality we used Stirling's formula
in the form $\log(C^K/K!)=-K\log K+
O_{B_0}(K)=-(\lambda+o(1))u$.
For every reduced ratio $x/y=h/k$ we have $h,k\le Q^{2\rho}$.
Thus $4hk\le q$ for large $q$, since $4\rho<1$.
It follows from \eqref{eq:fixed} and \eqref{eq:norm} that
\[
 \Delta_1(q)+\Delta_2(q)\ll Q^{-1/2+\rho}u M_1^2
 \le Q^{-1/2+3\rho-\lambda+o(1)}=o(1/u).
\]
The last step uses $3\rho-\lambda=2\alpha^2(1+B_0^{-2})<1/2$.
In the fourth moment $m,n\le Q^{4\rho}$, so $m+n<q$ and $\Delta_4(q)=0$.
Proposition~\ref{prop:count} and \eqref{eq:shortS} now give
$\log t=-(2\alpha(1-B_0^{-1})+o(1))\Psi(q)$ and $T\ll_c u/v$.
Since $2\alpha(1-B_0^{-1})>c$, increasing the threshold to the
one in the theorem proves the claim.
\end{proof}

\newpage
\section{The height of the resonator}\label{sec:height}
In both results involving $\Phi$, the leading term in the exponent is
$-2S$, with $S\sim\sigma\alpha\Phi(Z)$ and $\sigma=1-\theta$.
The lower bound on $\beta$ in Lemma~\ref{lem:tail} ensures that the
omitted terms are negligible. Summing the errors over the support
imposes an upper bound on $\sigma\beta$. Under the two restrictions in
the table we can take $2\sigma\alpha\to\sqrt{\sigma}$ at fixed $\theta$
in both families. For prime conductors this requires allowing the
exponent in the bound for the exceptional set to approach $1$.

\begin{center}
\renewcommand{\arraystretch}{1.22}
\begin{tabular*}{.96\textwidth}{@{\extracolsep{\fill}}lccc@{}}
\toprule
Family & Allowed exponents & Block cutoff & Error constraint\\
\midrule
Quadratic, under GRH & $0,1$ & $\alpha^2<\beta$ & $\sigma\beta<1/4$\\
Almost all prime conductors & $-1,0,1$ & $2\alpha^2<\beta$ & $\sigma\beta<1/2$\\
\bottomrule
\end{tabular*}
\end{center}

To obtain the bound for the exceptional set in Theorem~\ref{thm:almost}
we also need $\sigma\beta<c^2/2+\eps$, whence
$\theta<2\eps/(c^2+2\eps)$. We can choose $\theta$ small enough for
any fixed $c<1$, though the constants need not be uniform as $c$
approaches $1$.

For a single prime $q$, the bounds on the numerator and denominator
in \eqref{eq:shortset} let us apply Bettin's estimate to every pair
and rule out off-diagonal congruences in the fourth moment.
If the omitted terms have sufficiently small total absolute weight,
the height bound also limits the exponent. This holds for both
index sets of Section~\ref{sec:blocks}.

\begin{proposition}\label{prop:height}
Let $b\in\{1,2\}$, suppose \eqref{eq:common} holds, and take a set
$\cM\subseteq\cU_b$ with $\Ht(x)\le Z^{H_0}$ for every $x\in\cM$,
where $H_0>0$ is fixed. If, for every fixed $A_0>0$,
\[
 \sum_{\substack{x,y\in\cU_b\\x\notin\cM\ \mathrm{or}\ y\notin\cM}}
 |r_xr_y|K(x,y)=o(u^{-A_0}\Hcal_b),
\]
then
\[
 2S\le\left(2\sqrt{H_0/b}+o(1)\right)\Psi(Z).
\]
\end{proposition}
\begin{proof}
Under the probability measure of Section~\ref{sec:tails}, we have
$\Pr(x\notin\cM)=o(u^{-A_0})$ for every fixed $A_0>0$ by \eqref{eq:pos}.
On the full set $\cU_b$, $\log\Ht(x)\le\sum_{\ell\in\cP}\log\ell\le u^{O(1)}$.
The omitted indices thus contribute a negligible amount to the mean
logarithmic height. By \eqref{eq:probability},
\[
 (b+o(1))\sum_{\ell\in\cP}a_\ell^2\log\ell
 =\sum_{\ell\in\cP} bP_{b,\ell}\log\ell
 =\mathbb E[\log\Ht(x)]\le H_0u+o(1).
\]
The contribution of primes $\ell\le u$ to $S$ is $O(\sqrt u/v)$ by
the prime number theorem. For the remaining primes, Cauchy--Schwarz gives
\[
 \left(\sum_{\substack{\ell\in\cP\\\ell>u}}\frac{a_\ell}{\sqrt\ell}\right)^2
 \le\left(\sum_{\ell\in\cP}a_\ell^2\log\ell\right)
 \left(\sum_{\substack{\ell>u\\\ell\ {\rm prime}}}\frac1{\ell\log\ell}\right)
 \le\left(\frac{H_0}{b}+o(1)\right)\frac{u}{v},
\]
since the last prime sum is asymptotic to $1/v$. This proves the claim.
\end{proof}
For the support in \eqref{eq:shortset} one can take $b=2$ and $H_0=2\alpha^2$.
As $B_0$ increases, the leading coefficient of $2S$ in \eqref{eq:shortS}
approaches the upper bound $2\alpha$ in Proposition~\ref{prop:height}.
Thus the height restriction together with the bound on the omitted
terms prevents this construction from reaching the $\Phi$ scale for
every prime. The proposition gives no lower bound for the smallest
nonzero central value.

\newpage
\pdfbookmark[1]{References}{references}
\begingroup
\small

\smallskip
\noindent\emph{Citation convention.} Where an arXiv version is listed,
theorem, lemma and equation numbers refer to that version.
\par
\vspace{10pt}
\pdfbookmark[1]{Author information}{authors}
\hrule height .35pt
\setlength{\parskip}{0pt}
\raggedright
\address{(Zikang Dong) School of Mathematical Sciences, Soochow University, Suzhou 215006, P. R. China}
\email{zikangdong@gmail.com}
\address{(Weijia Wang) School of Mathematics, Shandong University, Jinan 250100, P. R. China}
\email{weijiawang@amss.ac.cn}
\address{(Hao Zhang) School of Mathematics, Hunan University, Changsha 410082, P. R. China}
\email{zhanghaomath@hnu.edu.cn}
\address{(Shengbo Zhao) School of Mathematical Sciences, Key Laboratory of Intelligent Computing and Applications (Tongji University), Ministry of Education, Tongji University, Shanghai 200092, China}
\email{shengbozhao@hotmail.com}
\endgroup
\end{document}